\documentclass[11pt]{amsart}

\usepackage{amsmath,amssymb,amsthm}
\usepackage[mathscr]{eucal}
\usepackage[hidelinks]{hyperref}

\numberwithin{equation}{section}
\allowdisplaybreaks[2]

\theoremstyle{plain}
\newtheorem{theorem}{Theorem}
\newtheorem{lemma}[theorem]{Lemma}
\newtheorem{proposition}[theorem]{Proposition}
\newtheorem{corollary}[theorem]{Corollary}
\newcommand{\R}{\mathbb{R}}
\newcommand{\one}{\mathbf{1}}
\newcommand{\adm}{\widetilde{\Gamma}_k}

\title
{Pogorelov estimates for sum Hessian equations on the natural admissible set}

\begin{document}
\author{Changyu Ren}
\address{School of Mathematical Science\\
Jilin University\\ Changchun\\ China}
\email{rency@jlu.edu.cn}
\author{Ziyi Wang}
\address{School of Mathematical Science\\
Jilin University\\ Changchun\\ China}
\email{ziyiw23@mails.jlu.edu.cn}
\thanks{Research of the first author is supported by NSFC Grant No. 12571216.}
\begin{abstract}
We study the Dirichlet problem for
Sum Hessian equations. We establish the Pogorelov estimate for
$2\le k\le n\le2k$.
The estimate allows general gradient dependence and requires neither
semiconvexity of the solution nor an a priori lower bound for
$\sigma_k$.
\end{abstract}

\maketitle

\section{Introduction}

In this paper, we study Pogorelov estimates for the two-term sum Hessian
equation
\begin{equation}\label{eq:problem}
  \begin{cases}
    F(D^2u):=\sigma_k(D^2u)+\alpha\sigma_{k-1}(D^2u)=f(x,u,Du),&x\in\Omega,\\
    u=0,&x\in\partial\Omega,
  \end{cases}
\end{equation}
where the constant $\alpha>0$, $2\le k\le n\le2k$.
Denote $\sigma_k(D^2u)=\sigma_k(\lambda(D^2u))$ as the $k$-th
elementary symmetric function of the eigenvalue vector of $D^2u$. Namely, for $\lambda=(\lambda_1,\ldots,\lambda_n)\in\mathbb R^n$,
\begin{equation*}
\sigma_k(\lambda)=\sum_{1\leq i_1<\cdots<i_k\leq
n}\lambda_{i_1}\cdots\lambda_{i_k},\quad \sigma_0=1.
\end{equation*}
The admissibility condition required is
\begin{equation}\label{admissible}
\lambda(D^2u)\in\adm,
\end{equation}
where
\begin{equation*}
\Gamma_j^N=\{\lambda\in\R^N|\sigma_m(\lambda)>0,\ 1\le m\le j\},\quad \adm=\{\lambda\in\Gamma_{k-1}^n|F(\lambda)>0\}.
\end{equation*}

Second-order estimates are a central ingredient in the regularity and
existence theory of fully nonlinear elliptic equations. The classical
Dirichlet theory for functions of the Hessian eigenvalues was developed
by Caffarelli-Nirenberg-Spruck \cite{CNS}. Chou-Wang
\cite{ChouWang} established a variational theory for Hessian equations
and obtained weighted interior estimates for the $k$-Hessian equation
with gradient-independent prescribed data. Guan \cite{G} developed
second-order estimates for fully nonlinear elliptic equations on Riemannian 
manifolds, using the geometry of level hypersurfaces and suitable subsolution conditions.
For degenerate equations with gradient-independent data, Jiao-Jiao \cite{JJ}
obtained Pogorelov estimates for $k$-Hessian and prescribed curvature equations,
with applications to interior $C^{1,1}$ regularity.
\par
When the right-hand side
depends on $Du$, differentiation of the equation produces additional
terms involving the large Hessian eigenvalues. For this problem,
Li-Ren-Wang \cite{LiRenWang2016} proved Pogorelov estimates under
$(k+1)$-convexity. Lu \cite{L} developed a concavity inequality using
eigenvalue separation in a curvature estimate problem. Tu \cite{Tu} obtained Pogorelov estimates
for admissible solutions of the $(n-1)$-Hessian equation by developing
a concavity inequality adapted to its third-order terms. Zhang \cite{Z}
established a strengthened concavity inequality under a semiconvexity assumption.
\par
Linear combinations of elementary symmetric functions also arise in
geometric analysis and in the theory of fully nonlinear equations.
Krylov \cite{Krylov} and Dong \cite{HDong} studied nonlinear elliptic
equations involving elementary symmetric functions. Curvature estimates
for convex solutions of related combinations were obtained by Li-Ren-Wang \cite{LiRenWang2019}, while Guan-Zhang \cite{GuanZhang}
investigated a class of curvature-type equations with mixed Hessian
terms. Chen-Lu-Tu-Xiang \cite{CLTX} established Pogorelov estimates for mixed
Hessian equations with variable coefficients, treating both nondegenerate and
certain degenerate cases. The operator in \eqref{eq:problem} is a basic example of
this family. Its two summands have different degrees, so the
homogeneity identities for a single Hessian operator require a
corresponding modification.

A function with Hessian eigenvalues in $\Gamma_k^n$ is called
$k$-convex. In particular, the admissible solution of \eqref{eq:problem} is
$(k-1)$-convex, but $\sigma_k(D^2u)$ is allowed to be negative.
The ellipticity of the sum operator on this set, and the associated
concavity properties, were studied in \cite{LiRenWang2019,LiuRen}.

Liu-Ren \cite{LiuRen} established the Pogorelov estimate
\begin{equation*}
  (-u)\Delta u\le C
\end{equation*}
for $k$-convex solutions of the zero Dirichlet problem for
\eqref{eq:problem}. On the larger admissible set $\adm$, they
also treated $k=2,3$ for general positive right-hand sides and
obtained estimates for other orders under convexity of $f^{1/k}$ in
the gradient variable. Subsequent work has enlarged the classes of
solutions for which Pogorelov estimates are available. Jin-Xu
\cite{JinXu} and Liang-Yan-Zhu \cite{LiangYanZhu} proved estimates
under admissibility and semiconvexity assumptions.
Li-Ren \cite{LiRen} obtained estimates assuming a lower bound for
$\sigma_k(D^2u)$, and removed that additional condition when $k=n$.
For combinations of several Hessian orders, Dong-Xu-Zhang
\cite{DongXuZhang} developed a method based on concavity of the sum
operator under a real-root condition and the corresponding
admissibility hypotheses. Their estimates use dynamic semiconvexity
when the highest order satisfies $2\le k\le n-2$, while the orders
$k=n-1,n$ can be treated without that additional condition.

Recent progress on spectral concavity provides further tools for this
problem. Yan \cite{Yan} established a concavity inequality for
$\sigma_k$ that controls the quadratic form arising in the second
variation of $\log\lambda_{\max}$. For $n/2\le k<n$, its
applications include global curvature estimates for closed star-shaped
$k$-convex hypersurfaces with general positive prescribed data
depending on position and normal, as well as global-to-boundary
estimates for Euclidean Hessian equations. Yang \cite{Yang} obtained
curvature estimates for strictly star-shaped $k$-convex
hypersurfaces in the range $3\le k<n<2k$ using fractional-linear
transformations and logarithmic concavity of hyperbolic polynomials.
Yang also treats the borderline case $n=2k$ in a more recent private manuscript.
These developments identify spectral inequalities that are useful in
maximum-principle arguments with gradient-dependent right-hand sides.

The purpose of this paper is to establish a weighted estimate on the
whole set $\adm$ throughout the range $n\le2k$, allowing general
gradient dependence. The estimate requires no semiconvexity condition,
no lower bound for $\sigma_k(D^2u)$, and no convexity assumption on
the right-hand side in its gradient variable.

\begin{theorem}\label{thm:main}
Suppose that $u\in C^4(\Omega)\cap C^{0,1}(\overline\Omega)$ satisfying \eqref{admissible} is a solution of \eqref{eq:problem}
in a bounded domain $\Omega\subset\R^n$, where
$f\ge f_0>0$ and $\|f\|_{C^{1,1}}\le K$. Then there exist
\(\beta\ge1\) and \(C>0\), depending only on
\(n,k,\alpha,\Omega,\|u\|_{C^{0,1}(\overline\Omega)},f_0,K\),
such that
\begin{equation}\label{eq:estimate}
  \sup_\Omega(-u)^\beta\Delta u\le C.
\end{equation}
\end{theorem}

The proof begins with the identity
\begin{equation*}
  F(\lambda)=\sigma_k(\lambda,\alpha).
\end{equation*}
For $\lambda\in\adm$, the augmented vector
$(\lambda,\alpha)$ belongs to $\Gamma_k^{n+1}$. If $n<2k$,
Yan's spectral inequality in dimension $n+1$ can be applied to the
variation $(\xi,0)$, which keeps the last eigenvalue fixed. The
critical dimension $n=2k$ requires an additional argument.

The paper is organized as follows. In section~\ref{sec:lifting} we give
the preliminary knowledge. Section~\ref{sec:critical} treats the spectral inequality,
mainly focusing on the critical case
$n=2k$. Section~\ref{sec:contact} derives the inequality for
the largest eigenvalue, including points of multiplicity.
Section~\ref{sec:weighted} completes the proof of Theorem \ref{thm:main}.

\section{Preliminary}\label{sec:lifting}

By rotating the coordinates, we diagonalize the Hessian and $\lambda_1\ge\cdots\ge\lambda_n$.
It suffices to consider $\lambda_1>\alpha$.
We recall some basic definitions and properties as follows.
\begin{proposition}\label{eq:lift}We have
\par
(1) $F_i:=\frac{\partial F}{\partial\lambda_i}=\sigma_{k-1}(\lambda|i)+\alpha\sigma_{k-2}(\lambda|i)>0$;
\par
(2) $F_{ij}:=\frac{\partial^2F}{\partial\lambda_i\partial\lambda_j}=\sigma_{k-2}(\lambda|ij)+\alpha\sigma_{k-3}(\lambda|ij)>0$, $i\ne j$;
\par
(3) $\displaystyle\sum_i^nF_i\lambda_i=kF-\alpha\sigma_{k-1}(\lambda)\le kF$;
\par
(4) $\lambda_1F_1\ge\frac{k}{n+1}F$.
\end{proposition}
\begin{proof}
(1)-(3) can be found in \cite{LiuRen}, (4) can be found in \cite{HouMaWu}.
\end{proof}

The following lemma comes from \cite{RenWang2}.

\begin{lemma}\label{lem1}
If $\lambda\in\Gamma_k^n$, $\lambda_1\ge\cdots\ge\lambda_n$ and $\lambda_i\le0$, then
\begin{equation*}
  -\lambda_i\le\frac{n-k}{k}\lambda_1.
\end{equation*}
\end{lemma}

Form the preceding lemma we can get the following corollary.

\begin{corollary}\label{lem:shift}
Let $h=\alpha/(n-k+1)$. If $\lambda\in\adm$ and $n\le2k$, then
\begin{equation}\label{eq:shift}
  \lambda_i\ge-\frac{n-k}{k}\lambda_1-\frac nk h,
  \quad
  \frac{\lambda_1+\lambda_i}{\lambda_1-\lambda_i}
  \ge-\frac{nh}{k\lambda_1},
\end{equation}
where $\lambda_i<\lambda_1$ in the second inequality.
\end{corollary}

\begin{proof}
For $h=\alpha/(n-k+1)$, we have
$\lambda+h\one\in\Gamma_k^n$. Indeed, the translation formula
\begin{equation*}
  \sigma_j(\lambda+h\one)
  =\sum_{l=0}^j\binom{n-l}{j-l}
     h^{j-l}\sigma_l(\lambda)
\end{equation*}
has positive terms when $j<k$. When $j=k$, the sum of its last
two terms is $F(\lambda)>0$. From
Lemma \ref{lem1}, we obtain
\begin{equation*}
  \lambda_i+h\ge-\frac{n-k}{k}(\lambda_1+h).
\end{equation*}
So we obtain the first inequality. Since $n\le2k$, it follows that $\lambda_1+\lambda_i\ge-\frac{n}{k}h$. If $\lambda_1+\lambda_i<0$,
then $\lambda_1-\lambda_i>\lambda_1$ and $\frac{\lambda_1+\lambda_i}{\lambda_1-\lambda_i}
  \ge-\frac{nh}{k\lambda_1}$.
\end{proof}

\section{Spectral inequality}
\label{sec:critical}

In this section we will prove an important inequality.
\begin{lemma}\label{lem}
Suppose that $2\le k\le n\le2k$, $\lambda\in\adm$, $0<\varepsilon<1$ and $0<F\le K$. If
$\lambda_1$ is sufficiently large and
$\lambda_1=\cdots=\lambda_m>\lambda_{m+1}$, with the last
inequality omitted when $m=n$, then every $\xi\in\R^n$ satisfying
$\xi_2=\cdots=\xi_m=0$ obeys
\begin{equation}\label{eq:spectral}
  \frac{2}{F}\left(\sum_iF_i\xi_i\right)^2
  -\sum_{i,j}F_{ij}\xi_i\xi_j
  +2\sum_{p>m}\frac{F_p\xi_p^2}{\lambda_1-\lambda_p}
  \ge(1-\varepsilon)\frac{F_1\xi_1^2}{\lambda_1}.
\end{equation}
\end{lemma}

\begin{proof}
\par
When $n<2k$, we can choose
\begin{equation*}
  0<1-\varepsilon<\min\left\{
    \frac{2k}{n+1},\ 1+\frac{2k-n-1}{2k^2+n+1}
  \right\}
\end{equation*}
and the variation $(\xi,0)$ whose additional coordinate has zero variation.
In this case \eqref{eq:spectral} is a known result in \cite{Yan}.
\par
In the case $n=2k$ where \cite{Yan} only allows
$1-\varepsilon<\frac{2k}{2k+1}$,
Choose a sufficiently small $\delta=\delta(n,k)>0$. If
$\lambda_n\ge-\delta\lambda_1$, noticing that $\xi_2=\cdots=\xi_m=0$ and 
$\lambda_1-\lambda_p\le(1+\delta)\lambda_1$, \eqref{eq:spectral} still holds due to
the conclusion from \cite{DongXuZhang}.
\par
Now suppose that $\lambda_n\le-\delta\lambda_1$. By normalizing, we set
\begin{equation*}
  \tilde\lambda=\frac{\lambda}{\lambda_1},\quad\tilde\alpha=\frac{\alpha}{\lambda_1},\quad g=D_{\tilde\lambda}\sigma_k(\tilde\lambda,\tilde\alpha),\quad J=D_{\tilde\lambda}^2\sigma_k(\tilde\lambda,\tilde\alpha).
\end{equation*}
Then 
\begin{equation*}
  \sigma_k(\tilde\lambda,\tilde\alpha)=\frac{F}{\lambda_1^k}\le\frac{K}{\lambda_1^k},\quad g_i=\frac{F_i}{\lambda_1^{k-1}},\quad J_{ij}=\frac{F_{ij}}{\lambda_1^{k-2}}.
\end{equation*}
Multiplying both sides of
\eqref{eq:spectral} by $\lambda_1^{2-k}$ gives the equivalent inequality
\begin{equation}\label{eq:normalized}
  \frac{2(g\cdot\xi)^2}{\sigma_k(\tilde\lambda,\tilde\alpha)}-J[\xi,\xi]
  +2\sum_{p>m}\frac{g_p\xi_p^2}{1-\tilde\lambda_p}
  -(1-\varepsilon)g_1\xi_1^2\ge0.
\end{equation}

Consider an arbitrary sequence of $\lambda$ with $\lambda_1\to\infty$.
Since $\tilde\lambda_1=1$ and $\sum_i \tilde\lambda_i>0$, all components are bounded.
Thus we can choose a subsequence such that $\tilde\lambda\to \Lambda$ and $\Lambda_1=1$, $\Lambda_n\le-\delta$.
Due to $\tilde\alpha\to0$ and $(\tilde\lambda,\tilde\alpha)\in\Gamma_k^{n+1}$, for $1\le j\le k$ we have
\begin{equation*}
  \sigma_j(\tilde\lambda,\tilde\alpha)=\sigma_j(\tilde\lambda)+\tilde\alpha\sigma_{j-1}(\tilde\lambda)>0.
\end{equation*}
Passage to the limit gives
\begin{equation*}
  \sigma_j(\Lambda)\ge0,
\end{equation*}
which yields $\Lambda\in\overline{\Gamma_k^n}$. Particularly, since $\sigma_k(\tilde\lambda)=\sigma_k(\tilde\lambda,\tilde\alpha)-\tilde\alpha\sigma_{k-1}(\tilde\lambda)$,
we have $\sigma_k(\Lambda)=0$.

Denote $G=D\sigma_k(\Lambda)$ and
$J_0=D^2\sigma_k(\Lambda)$.
Continuity gives $G_i\ge0$.
If $G_i=\sigma_{k-1}(\Lambda|i)=0$, then from
\begin{equation*}
\sigma_k(\Lambda)=\sigma_k(\Lambda|i)+\Lambda_i\sigma_{k-1}(\Lambda|i)=0
\end{equation*}
we have
\begin{equation*}
  \sigma_k(\Lambda|i)=0.
\end{equation*}
For the real-rooted polynomial $P(z)=\prod_{j=1}^{n-1}(z+(\Lambda|i)_j)$, 
its $(n-k-1)$-th derivative and $(n-k)$-th derivative at origin satisfy
\begin{equation*}
  P^{(n-k-1)}(0)=(n-k-1)!\sigma_k(\Lambda|i)=0,\quad P^{(n-k)}(0)=(n-k)!\sigma_{k-1}(\Lambda|i)=0.
\end{equation*}
Thus, zero is a root of at least multiplicity 2 of $P^{(n-k-1)}$. This means zero is a root of at least multiplicity $n-k+1$ of $P$, 
and then $\Lambda|i$ has at most $k-2$ nonzero components. So $\Lambda$ has at most
$k-1$ nonzero components. Consequently, when $z>0$, the real-rooted polynomial
\begin{equation*}
  \prod_{\Lambda_j\ne0}(z+\Lambda_j)=\sum_{i=0}^l\sigma_i(\Lambda)z^{l-i}>0,
\end{equation*}
where $l\le k-1$ is the number of nonzero components. But for $z=-\Lambda_n>0$, the polynomial above equals 0.
This contradiction leads to the conclusion that $G_i>0$.
\par
By compactness of the set of $\Lambda$, there are $c_\delta,C_\delta>0$ such that, in this branch,
for all sufficiently large $\lambda_1$,
\begin{equation}\label{eq:coefficients}
  c_\delta\le g_i\le C_\delta.
\end{equation}
\par
Let $M$ be the multiplicity of $\Lambda_1=1$. For $v\in\R^n$
satisfying $G\cdot v=0$ and $v_2=\cdots=v_M=0$, define
\begin{equation*}
  B_\varepsilon(\Lambda,v)
  =-J_0[v,v]+2\sum_{p>M}\frac{G_pv_p^2}{1-\Lambda_p}
  -(1-\varepsilon)G_1v_1^2.
\end{equation*}
Next we prove $B_0(\Lambda,v)\ge0$. For given $0<\varepsilon<1$, choose a vector
$w$ satisfying $w_1>w_2>\cdots>w_n>0$, and set
$\tilde\Lambda=\Lambda+t\one+t^2w$, where $t>0$ and $t\to0$. The translation formula
gives $\tilde\Lambda\in\Gamma_k^n$. The largest component of $\tilde\Lambda$
is of multiplicity 1, and $\frac{\sigma_k(\tilde\Lambda)}{(\tilde\Lambda_1)^k}\to0$. Set
\begin{equation*}
  \tilde v=v-\frac{D\sigma_k(\tilde\Lambda)\cdot v}{\sigma_{k-1}(\tilde\Lambda|1)}e_1.
\end{equation*}
Note that $\tilde v_2=\cdots=\tilde v_M=0$. Since $G_1>0$, we have $\tilde v\to v$ and
$D\sigma_k(\tilde\Lambda)\cdot \tilde v=0$.
\par
From \cite{Yan}, we have
\begin{align*}
  &\frac{2}{\sigma_k(\tilde\Lambda)}\left(\sum_i\sigma_{k-1}(\tilde\Lambda|i)\tilde v_i\right)^2
  -\sum_{i,j}\sigma_{k-2}(\tilde\Lambda|ij)\tilde v_i\tilde v_j
  +2\sum_{2\le p\le n}\frac{\sigma_{k-1}(\tilde\Lambda|p)\tilde v_p^2}{\tilde\Lambda_1-\tilde\Lambda_p}\\
  =&-\sum_{i\ne j}\sigma_{k-2}(\tilde\Lambda|ij)\tilde v_i\tilde v_j+2\sum_{p>M}\frac{\sigma_{k-1}(\tilde\Lambda|p)\tilde v_p^2}{\tilde\Lambda_1-\tilde\Lambda_p}\\
  \ge&(1-\varepsilon)\frac{\sigma_{k-1}(\tilde\Lambda|1)\tilde v_1^2}{\tilde\Lambda_1}.
\end{align*}
Thus $t\to0$ gives $B_\varepsilon(\Lambda,v)\ge0$, and then
let $\varepsilon\to0$ we obtain $B_0(\Lambda,v)\ge0$.
\par
Meanwhile, by concavity on $\Gamma_k^n$ we have
\begin{align*}
  D^2(\sigma_k^\frac{1}{k})[\tilde v,\tilde v]
  =\frac{1}{k}\sigma_k^{\frac{1}{k}-1}D^2\sigma_k[\tilde v,\tilde v]-\frac{k-1}{k^2}\sigma_k^{\frac{1}{k}-2}(D\sigma_k\cdot\tilde v)^2=\frac{1}{k}\sigma_k^{\frac{1}{k}-1}D^2\sigma_k[\tilde v,\tilde v]\le0
\end{align*}
So taking the limit of $\tilde v$ gives $-J_0[v,v]\ge0$.
For $v\neq 0$, if $v_1\ne0$, then
$B_\varepsilon=B_0+\varepsilon G_1v_1^2>0$.
While $v_1=0$, due to $v_2=\cdots=v_M=0$, some $p>M$ satisfies $v_p\ne0$,
and $B_\varepsilon=-J_0[v,v]+2\sum_{p>M}\frac{G_pv_p^2}{1-\Lambda_p}>0$.
Hence $B_\varepsilon(\Lambda,v)>0$.
\par
If \eqref{eq:normalized} fails for sufficiently large $\lambda_1$, there is
a sequence of counterexamples $\lambda^{(j)}=(\lambda_1^{(j)},\cdots,\lambda_n^{(j)})$
with $\lambda_1^{(j)}\to\infty$. Because \eqref{eq:normalized} is homogeneous of degree 2 in $\xi$, 
we can take $|\xi^{(j)}|=1$.
Pass to a subsequence such that
\begin{equation*}
  \tilde\lambda^{(j)}=\frac{\lambda^{(j)}}{\lambda_1^{(j)}}\to \Lambda,\quad \tilde\alpha^{(j)}=\frac{\alpha}{\lambda_1^{(j)}},\quad\xi^{(j)}\to v,\quad |v|=1.
\end{equation*}
The multiplicity of the largest component for each $\tilde\lambda^{(j)}$ is $m\le M$.
Because \eqref{eq:normalized} fails, we have
\begin{equation*}
  0\le\frac{2(g^{(j)}\cdot\xi^{(j)})^2}{\sigma_k(\tilde\lambda^{(j)},\tilde\alpha^{(j)})}+2\sum_{p>m}\frac{g_p^{(j)}(\xi_p^{(j)})^2}{1-\tilde\lambda^{(j)}_p}
  \le J^{(j)}[\xi^{(j)},\xi^{(j)}]+(1-\varepsilon)g^{(j)}_1(\xi_1^{(j)})^2\le C,
\end{equation*}
where the last inequality depends on the bounds of $J^{(j)}$ and $g^{(j)}$.
Thus these nonnegative terms are
individually bounded along the sequence. Since $\sigma_k(\tilde\lambda^{(j)},\tilde\alpha^{(j)})\to0$, this
forces $G\cdot v=0$. For $2\le p\le m$, we have
$\xi_p^{(j)}=0$. For $m<p\le M$,
\eqref{eq:coefficients} and $1-\tilde\lambda_p^{(j)}\to0$ imply $v_p=0$.
Therefore discarding the first term of \eqref{eq:normalized} yields
\begin{equation*}
  -J^{(j)}[\xi^{(j)},\xi^{(j)}]+2\sum_{p>M}\frac{g_p^{(j)}(\xi_p^{(j)})^2}{1-\tilde\lambda^{(j)}_p}-(1-\varepsilon)g^{(j)}_1(\xi_1^{(j)})^2\le0,
\end{equation*}
which implies $B_\varepsilon(\Lambda,v)\le0$. This
contradiction proves the lemma.
\end{proof}

\section{An inequality involving the largest eigenvalue}\label{sec:contact}

In coordinates in which the Hessian is
diagonal, define
\begin{equation*}
  Lw=\sum_iF_iw_{ii}-\sum_l f_{p_l}w_l.
\end{equation*}
For this operator, by the inspiration of \cite{BCD}, we have the following lemma which will be used in the next section.

\begin{lemma}\label{lem:jacobi}
Suppose that $2\le k\le n\le2k$, $\lambda\in\adm$, $\lambda_1=\cdots=\lambda_m>\lambda_{m+1}$, $0<\varepsilon<1$ and $0<F\le K$.
Let $T$ be a $C^2$ function satisfying $T\ge\lambda_1$ in a neighborhood of
$x_0$, with equality at that point. If $\lambda_1$ is
sufficiently large, then at $x_0$
\begin{equation}\label{eq:jacobi}
  L\log T\ge-\varepsilon F_1\frac{T_1^2}{T^2}
  +\sum_{p>m}\frac{\lambda_1+\lambda_p}{\lambda_1-\lambda_p}F_p\frac{T_p^2}{T^2}-C(1+\lambda_1),
\end{equation}
where the constant $C$ depends only on $n$, $\|Du\|_{L^\infty(\Omega)}$, $f_0$ and $K$.
\end{lemma}

\begin{proof}
By direct computation, we have
\begin{equation}\label{eq4.1}
  L\log T=\frac{1}{\lambda_1}\Big(\sum_iF_iT_{ii}-\sum_lf_{p_l}T_l\Big)-\sum_iF_i\frac{T_i^2}{T^2}.
\end{equation}
For every
vector $w$ in the top eigenspace, the function
\begin{equation}\label{eq4.2}
T|w|^2-u_{ww}=T|w|^2-\sum_{i,j}^mu_{ij}w_iw_j\ge0
\end{equation}
and the equality holds at $x_0$. By differentiating \eqref{eq4.2}, at $x_0$ we obtain
\begin{equation*}
  u_{ijl}=T_l\delta_{ij}\quad(1\le i,j\le m).
\end{equation*}
In particular, $T_i=u_{11i}$. If $2\le p\le m$, then
$u_{pp1}=u_{1pp}=0$ and
$T_p=0$. Along $x(t)=x_0+te_i$, choose a unit
vector field
\begin{equation*}
  w(t)=\frac{e_1+t\sum_{p>m}u_{1pi}(\lambda_1-\lambda_p)^{-1}e_p}
       {\left|e_1+t\sum_{p>m}u_{1pi}(\lambda_1-\lambda_p)^{-1}e_p\right|}.
\end{equation*}
Differentiating $T-u_{ww}$ twice along this curve yields
\begin{equation}\label{eq:contact}
  T_{ii}\ge\frac{d^2}{dt^2}u_{w(t)w(t)}(x(t))\Big|_{t=0}
  =u_{11ii}+2\sum_{p>m}\frac{u_{1pi}^2}{\lambda_1-\lambda_p}.
\end{equation}
\par
Differentiating the equation in \eqref{eq:problem} twice in the $e_1$ direction gives
\begin{equation}\label{eq:twice}
  \sum_iF_i u_{ii11}
  =D_{11}f-\sum_{i,j}F_{ij}u_{ii1}u_{jj1}
  +2\sum_{i<j}F_{ij}u_{ij1}^2.
\end{equation}
On the other hand, by direct expansion we obtain
\begin{equation}\label{eq:source1}
  |D_1f|=|f_{x_1}+f_zu_1+\sum_lf_{p_l}u_{l1}|\le C(1+\lambda_1)
\end{equation}
and
\begin{equation}\label{eq:source2}
  D_{11}f-\sum_l f_{p_l}u_{11l}\ge-C(1+\lambda_1^2).
\end{equation}
Substituting \eqref{eq:contact}, \eqref{eq:twice} and \eqref{eq:source2} into \eqref{eq4.1} yields
\begin{align*}
  L\log T\ge&-\frac{1}{\lambda_1}\sum_{i,j}F_{ij}u_{ii1}u_{jj1}+\frac{2}{\lambda_1}\sum_i\sum_{p>m}\frac{F_iu_{1pi}^2}{\lambda_1-\lambda_p}\\ &+\frac{2}{\lambda_1}\sum_{i<j}F_{ij}u_{ij1}^2-\sum_iF_i\frac{u_{11i}^2}{\lambda_1^2}-C(1+\lambda_1)\\
  \ge&-\frac{1}{\lambda_1}\sum_{i,j}F_{ij}u_{ii1}u_{jj1}+\frac{2}{\lambda_1}\sum_{p>m}\frac{F_pu_{1pp}^2}{\lambda_1-\lambda_p}-F_1\frac{u_{111}^2}{\lambda_1^2}\\
  &+\sum_{p>m}\Big(\frac{2\lambda_1F_1}{\lambda_1-\lambda_p}+2\lambda_1F_{1p}-F_p\Big)\frac{u_{11p}^2}{\lambda_1^2}-C(1+\lambda_1)\\
  \ge&-\varepsilon F_1\frac{u_{111}^2}{\lambda_1^2}+\sum_{p>m}\frac{\lambda_1+\lambda_p}{\lambda_1-\lambda_p}F_p\frac{u_{11p}^2}{\lambda_1^2}-C(1+\lambda_1),
\end{align*}
where we use \eqref{eq:spectral}, \eqref{eq:source1} and $F_p-F_1=(\lambda_1-\lambda_p)F_{1p}$
in the last inequality. Hence \eqref{eq:jacobi} follows.
\end{proof}

\section{Proof of Theorem \ref{thm:main}}\label{sec:weighted}

Since $u\in C^{0,1}(\overline\Omega)$, the auxiliary function is not guaranteed to tend to $0$ as it approaches the boundary.
Consequently, the existence of the interior maximum cannot be guaranteed.
Thus, we choose a constant $s>0$ such that $\Omega_s=\{u<-s\}$ is nonempty, and in
$\Omega_s$ we consider $v=-u-s$. For constants $A>0,\beta\ge1$ to be
chosen, we construct an auxiliary function
\begin{equation*}
  v^\beta\lambda_{\max}(D^2u)\exp(\frac{A|Du|^2}{2}).
\end{equation*}
Since $\overline{\Omega_s}\subset\Omega$, this function attains a
positive maximum $Q$ at an interior point $x_0$. To use Lemma \ref{lem:jacobi}, set
\begin{equation*}
  T=Qv^{-\beta}\exp(-\frac{A|Du|^2}{2}).
\end{equation*}
Then $T\ge \lambda_{\max}$ with equality at $x_0$, and
\begin{equation}\label{eq5.1}
\log T+\beta\log v+\frac{A|Du|^2}{2}=\log Q.
\end{equation}
Thus, in diagonal coordinates,
\begin{equation}\label{eq:stationary}
  \frac{T_i}{T}=\frac{\beta u_i}{v}-A\lambda_i u_i.
\end{equation}
By Proposition \ref{eq:lift},
\begin{equation}\label{eq:H}
  \sum_iF_i\lambda_i^2\ge F_1\lambda_1^2\ge\frac{kf_0}{n+1}\lambda_1,
\end{equation}
\begin{equation}\label{eq:logv}
  L\log v
  =-\frac{\sum_iF_i\lambda_i-\sum_j f_{p_j}u_j}{v}
   -\sum_iF_i\frac{u_i^2}{v^2}
  \ge-\frac Cv-\sum_iF_i\frac{u_i^2}{v^2}.
\end{equation}
Using the first derivative of the equation \eqref{eq:problem}, we have
\begin{equation}\label{eq:gradient}
\begin{aligned}
  L(\frac{|Du|^2}{2})=&\sum_iF_i\Big(\frac{|Du|^2}{2}\Big)_{ii}-\sum_lf_{p_l}\Big(\frac{|Du|^2}{2}\Big)_l\\
  =&\sum_iF_i\lambda_i^2+\sum_ju_j\sum_iF_iu_{iij}-\sum_j\sum_lf_{p_l}u_{lj}u_j\\
  =&\sum_iF_i\lambda_i^2+\sum_j u_j(f_{x_j}+f_z u_j)\ge\sum_iF_i\lambda_i^2-C,
\end{aligned}
\end{equation}
\par
Consider sufficiently large $\lambda_1$. Substituting \eqref{eq:jacobi}, \eqref{eq:gradient} and
\eqref{eq:logv} into \eqref{eq5.1}, we obtain
\begin{equation}\label{eq:maximum}
  \begin{aligned}
  0=&L\log T+\beta L\log v+AL\Big(\frac{|Du|^2}{2}\Big)\\
  \ge&A\sum_iF_i\lambda_i^2+\sum_{p>m}\frac{\lambda_1+\lambda_p}{\lambda_1-\lambda_p}F_p\frac{T_p^2}{T^2}-\varepsilon F_1\frac{T_1^2}{T^2}\\
    &-\beta\sum_iF_i\frac{u_i^2}{v^2}-C(1+\lambda_1)-CA-\frac{C\beta}{v}.
  \end{aligned}
\end{equation}
Here $C$ is independent of $A,\beta,\varepsilon,s$. Divide the
indices into
\begin{equation*}
  I=\{i>m|\lambda_i\ge-\lambda_1/2\},\quad
  J=\{1,\ldots,n\}\setminus I.
\end{equation*}
Thus, we have
\begin{equation}\label{eq5.2}
  \frac{\lambda_1+\lambda_p}{\lambda_1-\lambda_p}\ge\frac{1}{3},\quad p\in I,
  \quad|\lambda_i|\ge\frac{\lambda_1}{2},\quad i\in J.
\end{equation}
\par
Denote
$\eta=\max\{\varepsilon,nh/(k\lambda_1)\}$, where
$h$ is the same as in Corollary \ref{lem:shift}. Note that 
$T_p=0$ for $2\le p\le m$. By \eqref{eq:shift},
\begin{equation}\label{eq5.3}
  \sum_{p>m}\frac{\lambda_1+\lambda_p}{\lambda_1-\lambda_p}F_p\frac{T_p^2}{T^2}-\varepsilon F_1\frac{T_1^2}{T^2}
  \ge\frac13\sum_{i\in I}F_i\frac{T_i^2}{T^2}
       -\eta\sum_{i\in J}F_i\frac{T_i^2}{T^2}.
\end{equation}
\par
For $i\in I$, from \eqref{eq:stationary} and \eqref{eq5.2} we get
\begin{equation}\label{eq:I}
  \beta F_i\frac{u_i^2}{v^2}
  \le\frac2\beta F_i\frac{T_i^2}{T^2}
  +\frac{2A^2\|Du\|_\infty^2}{\beta}F_i\lambda_i^2.
\end{equation}
For $i\in J$, \eqref{eq:stationary} and
\eqref{eq5.2} give
\begin{equation}\label{eq:J}
  \begin{aligned}
  \eta F_i\frac{T_i^2}{T^2}+\beta F_i\frac{u_i^2}{v^2}\le&2\eta A^2\|Du\|_\infty^2F_i\lambda_i^2+(\beta+2\eta\beta^2)\frac{\|Du\|_\infty^2}{v^2}F_i\\
  \le&\left(2\eta A^2\|Du\|_\infty^2+\frac{4(\beta+2\eta\beta^2)\|Du\|_\infty^2}{(\lambda_1v)^2}\right)F_i\lambda_i^2.
  \end{aligned}
\end{equation}
\par
Substituting \eqref{eq5.3}, \eqref{eq:I} and \eqref{eq:J} into \eqref{eq:maximum}, we obtain
\begin{equation}\label{eq5.4}
  \begin{aligned}
  0\ge&A\sum_iF_i\lambda_i^2+\Big(\frac13-\frac2\beta\Big)\sum_{i\in I}F_i\frac{T_i^2}{T^2}-\sum_{i\in I}\frac{2A^2\|Du\|_\infty^2}{\beta}F_i\lambda_i^2\\
  &-\sum_{i\in J}\left(2\eta A^2\|Du\|_\infty^2+\frac{4(\beta+2\eta\beta^2)\|Du\|_\infty^2}{(\lambda_1v)^2}\right)F_i\lambda_i^2\\
  &-C(1+\lambda_1)-CA-\frac{C\beta}{v}.
  \end{aligned}
\end{equation}
\par
Notice that $\eta=\varepsilon$ for sufficiently large $\lambda_1$.
Choose $A\ge1$ so that
$Akf_0\ge4(n+1)(C+1)$, where $C$ is the coefficient of $\lambda_1$ in
\eqref{eq5.4}. Next choose $\beta\ge6$ and
$0<\varepsilon<1$ such that
\begin{equation*}
  \frac{2A^2\|Du\|_\infty^2}{\beta}\le\frac A8,
  \quad 2\varepsilon A^2\|Du\|_\infty^2\le\frac A8.
\end{equation*}
For $\lambda_1v$ sufficiently large, we also have
\begin{equation*}
  \frac{4(\beta+2\varepsilon\beta^2)\|Du\|_\infty^2}{(\lambda_1v)^2}\leq\frac A8,\quad\frac{C\beta}{\lambda_1v}\le\frac{Akf_0}{4(n+1)}.
\end{equation*}
Hence, combining with \eqref{eq:H} we obtain
\begin{equation*}
  \begin{aligned}
  0\ge&\frac A2\sum_iF_i\lambda_i^2-C(1+\lambda_1)-CA-\frac{C\beta}{\lambda_1v}\lambda_1\\
  \ge&\frac{Akf_0}{4(n+1)}\lambda_1-C(1+\lambda_1)-CA\\
  \ge&\lambda_1-C(1+A).
  \end{aligned}
\end{equation*}
Hence, at $x_0$, we always
have $\lambda_1\le C$ or $\lambda_1v\le C$.
\par
Since $0<v\le\|u\|_\infty$ and $\beta\ge1$, both alternatives
give $Q\le C$. Therefore
$\sup_{\Omega_s}v^\beta\lambda_{\max}(D^2u)\le C$.
Let $s\to0$ and we finally obtain
\eqref{eq:estimate}.\hfill\(\square\)

\section*{AI Statement}

Lemma \ref{lem} was developed with the assistance of AI tools. The authors
have verified the proof nd reorganized its presentation in this paper. AI
tools also assisted with the English translation and typesetting of the manuscript.
The authors take responsibility for the mathematical content and the final text.

\end{document}